\documentclass[a4paper,11pt]{article}
\usepackage[utf8]{inputenc}
\usepackage[T1]{fontenc}
\usepackage{graphicx}
\usepackage{amsmath,amsfonts,amssymb,amsthm}
\usepackage{mathtools}
\usepackage{mathrsfs}
\usepackage{bm}
\usepackage{color}
\usepackage{fullpage}
\usepackage{booktabs} 
 \usepackage{natbib}
 \usepackage{float}

\newif\ifannotated
\annotatedfalse   

\usepackage{xcolor}
\usepackage{marginnote}

\definecolor{myred}{rgb}{0.77, 0.0, 0.1}
\definecolor{crimson}{rgb}{0.86, 0.08, 0.24}
\definecolor{awesome}{rgb}{1.0, 0.13, 0.32}
\definecolor{newgreen}{rgb}{0.0,0.6,0.0}
\definecolor{malachite}{rgb}{0.04, 0.85, 0.32}
\definecolor{pastelgreen}{rgb}{0.47, 0.87, 0.47}
\definecolor{myturq}{rgb}{0.1, 0.7, 0.7}

\usepackage{hyperref}
\hypersetup{
  colorlinks,
  linkcolor=blue, %
  citecolor=blue, %
  linktoc=all %
}

\usepackage{relsize}

\renewcommand{\leq}{\leqslant}
\renewcommand{\geq}{\geqslant}

\renewcommand{\ln}{\log}
\usepackage{xspace}
\newcommand{\ie}{{i.e.}\@\xspace} 

\newcommand{\iid}{i.i.d.\@\xspace}

\ifannotated
  
  \newcommand{\note}[1]{\marginnote{\footnotesize\textcolor{newgreen}{#1}}}
\else
  
  \newcommand{\note}[1]{}
\fi

\newcommand{\E}{\mathbb E}
\renewcommand{\P}{\mathbb P}

\newcommand{\ind}{\bm 1}
\newcommand{\indic}[1]{\ind ( #1 )}

\newcommand{\bernoullidist}{\mathcal{B}}

\newtheorem{proposition}{Proposition}
\newtheorem{theorem}{Theorem}
\newtheorem{lemma}{Lemma}
\newtheorem{corollary}{Corollary}
\newtheorem{fact}{Fact}

\newtheorem{remark}{Remark}

\title{Minimax conditional distribution estimation under Kullback--Leibler loss}

\author{Sirine Louati\thanks{%
  De Vinci Research Center, De Vinci Higher Education, Paris La D\'efense, France;
  \texttt{sirine.louati@devinci.fr}.
  This work was carried out while the author was a PhD student at
  CREST, ENSAE, Institut Polytechnique de Paris.}}
\date{\today}

\begin{document}
\maketitle

\begin{abstract}
We study the problem of estimating conditional distributions on a finite 
alphabet under the Kullback--Leibler loss and derive sharp non-asymptotic 
guarantees. Given independent observations drawn from an unknown joint 
distribution, we aim to characterize the minimax behavior of the conditional 
Kullback--Leibler risk. We first show that upper bounds can be obtained via 
a reduction from conditional to joint distribution estimation. The main 
contribution of this work is the derivation of matching minimax lower bounds in probability which shows that high-probability guarantees for conditional 
distribution estimation are governed by the size of the joint alphabet. 
We further study the sparse regime where only a small fraction of the 
joint alphabet is observed. By transferring high-probability and 
expected-risk guarantees from joint distribution estimation via the same 
reduction principle, we obtain adaptive bounds depending on two effective sparsity parameters. Together, these results yield a complete minimax characterization in probability under the KL loss.
\end{abstract}

\tableofcontents

\section{Introduction} \label{sec:introduction} 
The estimation of conditional distributions on finite alphabets is a fundamental problem in statistics and information theory with applications ranging from language modeling and
classification to compression and sequential prediction. In natural language processing, language models estimate the conditional distribution of the next token given a context
\cite{bengio2003neural, brown2020language}, in reinforcement learning transition models
encode conditional distributions over next states given current states and actions \cite{sutton1998reinforcement, kakade2003sample} and in compression arithmetic coding with context models reduces to sequential conditional distribution estimation \cite{rissanen1976generalized, willems1995context-basic}. In all these settings, performance is naturally measured by the Kullback--Leibler divergence which simultaneously quantifies the excess prediction loss and the excess description length incurred by using an estimated model
in place of the true distribution.

A practically important instance of this problem arises when the covariate takes values in a continuous or high-dimensional space $\mathcal{Z}$ and one wishes to predict $Y$ using a
histogram which is a predictor that is constant on the cells of a fixed partition $\mathcal{P}= \{A_1, \ldots, A_k\}$ of $\mathcal{Z}$. Such partition-based estimators have been widely
studied in statistics and machine learning \cite{devroye2013probabilistic, lugosi1996consistency, nobel1996histogram}.
Setting $X = \phi(Z) \in \{1, \ldots, k\}$ where $\phi$ maps each point to its cell, the histogram estimation problem reduces exactly to estimating the conditional distribution
$P_{Y|X}$ on the finite alphabet $\mathcal{X} \times \mathcal{Y}$. As we formalize in Section~\ref{sec:histograms}, the Bayes-optimal histogram predictor is $P_{Y|X}$ and any estimator $\widehat{P}_{Y|X}$ of this conditional distribution yields a histogram predictor
whose excess prediction loss over the best histogram equals $R(\widehat{P}_{Y|X})$ and which corresponds to the
conditional KL risk studied in this paper. Our minimax bounds therefore directly characterize the statistical cost of histogram prediction with $k|\mathcal{Y}|$ playing the role of the
effective complexity of the histogram class. We note that this reduction from histogram to finite-alphabet estimation is specific to the log-loss and is a key feature of the KL divergence as a loss function. By contrast, the minimax rates for conditional density estimation under other losses or in the continuous-response setting require different tools
\cite{bilodeau2023minimax}.

Despite the central role of conditional distribution estimation in all these settings, the precise finite-sample minimax behavior of the conditional KL risk has remained largely uncharacterized and particularly in the high-probability regime. Our main result closes this gap by identifying the exact minimax rate in probability for this problem.

\subsection{Problem setting}
\label{sec:problem}

Let $\mathcal{X}$ and $\mathcal{Y}$ be finite alphabets. We observe \iid samples
$(X_i, Y_i)_{i=1}^n$ drawn from a joint distribution $P_{X,Y} = P_X \otimes P_{Y|X}$. Our goal is to estimate the conditional distribution $P_{Y|X}$ based on the sample and to quantify the accuracy of an estimator $\widehat{P}_{Y|X}$ in a non-asymptotic setting with guarantees holding with probability at least $1 - \delta$ for arbitrary confidence levels $\delta \in
(0,1)$. We restrict attention throughout to finite-alphabet models which allow for a precise non-asymptotic characterization of conditional estimation under the KL loss. Expected-risk bounds, while classical, may fail to capture the behavior of estimators on individual samples or in tail events. Indeed, in applications such as data compression or sequential prediction, a
single catastrophic prediction, for example assigning vanishingly small probability to an observed symbol, can dominate the total loss. High-probability guarantees provide a much
stronger and operationally relevant form of finite-sample control and are the natural notion in worst-case minimax theory.

\paragraph{Log-loss, KL divergence, and coding interpretation.}
For any conditional distribution $Q_{Y|X}$ sharing the same marginal $P_X$, we define the associated joint law $Q_{X,Y} = P_X \otimes Q_{Y|X}$ and the expected log-loss
\[
  \mathcal{L}(Q_{Y|X}) \coloneqq \E_{(X,Y)\sim P}\bigl[- \log Q_{Y|X}(Y \mid X)\bigr].
\]
A classical identity then yields
\[
  \mathcal{L}(Q_{Y|X}) - H(Y\mid X)
  = \E_{X\sim P_X}\bigl[\mathrm{KL}(P_{Y|X}, Q_{Y|X})\bigr]
  = \mathrm{KL}(P_{X,Y}, Q_{X,Y}) \geq 0,
\]
where
\[
  H(Y \mid X) \coloneqq -\E_{(X,Y)\sim P}\bigl[\log P_{Y|X}(Y \mid X)\bigr],
\]
is the conditional entropy~\cite{cover2006elements, csiszar2011information} with equality
if and only if $Q_{Y|X} = P_{Y|X}$, $P_X$-almost surely
(see~\cite{cover2006elements}, Ch.~2 and~\cite{csiszar2011information}, Sec.~2.6). Thus, $H(Y\mid X)$ is the minimal achievable expected log-loss and $P_{Y|X}$ is the unique Bayes-optimal predictor under log-loss, a property known as strict properness~\cite{gneiting2007strictly}.

Given an estimator $\widehat{P}_{Y|X}$ of $P_{Y|X}$ based on $n$ \iid samples
$(X_i, Y_i)_{i=1}^n$, the conditional KL risk is defined by
\[
  R(\widehat{P}_{Y|X})
  \coloneqq \mathcal{L}(\widehat{P}_{Y|X}) - H(Y\mid X)
  = \E_{X\sim P_X}\bigl[\mathrm{KL}(P_{Y|X}, \widehat{P}_{Y|X})\bigr],
\]
and measures the excess log-loss incurred by using $\widehat{P}_{Y|X}$ in place of the true conditional $P_{Y|X}$.
From the perspective of Shannon's source coding theorem~\cite{shannon1948mathematical}, $H(Y\mid X)$ equals the minimal expected code length for $Y$ given $X$ while $R(\widehat{P}_{Y|X})$ is the excess description length due to model mismatch~\cite{kullback1951information, cover2006elements}.
More recently, \cite{mourtada2025universal} proposed a geometric framework that connects
universal coding and statistical learning and in which the expected log-loss decomposes into a KL term and a metric complexity term determined by the intrinsic geometry of the model
class. This dual statistical and coding perspective makes KL risk a natural objective for conditional distribution estimation and motivates the search for sharp non-asymptotic guarantees in this setting.

Although sharp non-asymptotic guarantees for joint discrete distribution estimation were recently established in~\cite{mourtada2026estimation}, extending such results to the
conditional setting raises new technical challenges. The conditional risk $\E_{X\sim P_X}[\mathrm{KL}(P_{Y|X}, \widehat{P}_{Y|X})]$ involves
an average over $P_X$ which is itself unknown and estimated from data.
This coupling between marginal uncertainty and conditional accuracy makes naive plug-in strategies suboptimal in the high-probability regime and renders standard lower bound
constructions for joint distributions inapplicable without modification.
We prove that despite this structural difference conditional estimation exhibits the same minimax rates as joint estimation.

\paragraph{Our contributions.}
In this work, we study the problem of conditional distribution estimation under the Kullback--Leibler loss in a finite-alphabet setting and derive sharp non-asymptotic guarantees in probability. Our main contributions are summarized as follows.

\begin{itemize}

  \item \textbf{Reduction from conditional to joint estimation.} We show that the excess conditional log-loss is exactly equal to the Kullback--Leibler divergence between the true joint distribution and a joint distribution constructed from the estimated conditional law and the true marginal. Moreover, we prove that this conditional risk is always upper bounded by the KL divergence associated with any joint estimator sharing the same conditional component. This reduction provides a general principle that allows one to transfer guarantees for joint estimation directly to conditional distribution estimation.

  \item \textbf{High-probability upper bounds.} By leveraging recent non-asymptotic results for joint discrete distribution estimation, we derive explicit high-probability bounds for the conditional KL risk. In particular, we show that the conditional distribution induced by the joint Laplace estimator achieves with high probability a risk of order
    \[
      \frac{|\mathcal{X}||\mathcal{Y}| + \log(1/\delta)\log\log(1/\delta)}{n},
    \]
    while a confidence-dependent smoothing of the joint estimator yields the sharper rate
    \[
      \frac{|\mathcal{X}||\mathcal{Y}| + \log(|\mathcal{X}||\mathcal{Y}|)\log(1/\delta)}{n},
    \]
    which is optimal in its dependence on both the alphabet size and the confidence level.

  \item \textbf{Sparse adaptive bounds.} The reduction principle further yields
    distribution-dependent guarantees governed by the effective support size of the joint
    distribution. Applying this reduction to the high-probability and expected-risk bounds of
    \cite{mourtada2026estimation} gives matching results for the conditional KL risk with rates adapting to the sparsity of the observed joint alphabet.

  \item \textbf{Minimax lower bounds in probability.} We establish a minimax lower bound in probability for conditional distribution estimation under the KL loss. We show that, for
    any estimator, there exists a distribution such that, with probability at least of order
    $\delta$, the conditional KL risk is bounded from below by
    \[
      \frac{|\mathcal{X}||\mathcal{Y}| + \log(|\mathcal{X}||\mathcal{Y}|)\log(1/\delta)}{n}.
    \]
    This proves that the rates achieved by the confidence-dependent estimator are minimax optimal up to universal constants.

  \item \textbf{Application to histogram prediction.} As a consequence of the above, we characterize the minimax statistical cost of predicting $Y$ from a continuous or abstract covariate $Z$ using a fixed histogram with $k$ cells (Section~\ref{sec:histograms}). The excess prediction risk of the optimal histogram estimator over the best histogram predictor is of order $(k|\mathcal{Y}| + \log(k|\mathcal{Y}|)\log(1/\delta))/n$,
    and this rate is sharp. This provides a complete non-asymptotic characterization of the
    statistical difficulty of fixed-partition histogram prediction under log-loss.
\end{itemize}

\subsection{Paper outline}

This paper is organized as follows.

In Section~\ref{sec:upper-bounds}, we derive non-asymptotic upper bounds for conditional distribution estimation under the Kullback--Leibler loss.
We begin by comparing two natural estimation strategies and explain why a reduction from conditional to joint estimation is essential in confidence-dependent regimes. We then establish a general reduction principle showing that any guarantee for a joint estimator
immediately yields a bound for the conditional risk.

This principle is first applied to the classical Laplace estimator which serves as a baseline and then to a confidence-dependent joint estimator that achieves optimal dependence on both
the alphabet size and the confidence level (Theorems~\ref{thm:laplace} and~\ref{thm:confidence-dependent}).
We further extend this analysis to sparse regimes and derive distribution-dependent guarantees, both in probability and in expectation, based on effective support quantities (Theorems~\ref{thm:joint-mourtada-sparse} and~\ref{thm:sparse-expectation}). Section~\ref{sec:histograms} formalizes the connection to histogram prediction by showing that our bounds directly characterize the minimax cost of fixed-partition histogram estimation under log-loss (Proposition~\ref{prop:histogram_bayes} and Corollary~\ref{cor:histogram_estimator}).

Section~\ref{sec:lower-bounds} is devoted to minimax lower bounds in probability. We first provide intuition and preliminary constructions and then establish matching lower bounds through a combination of dimension-dependent and confidence-dependent arguments.
These results show that the rates achieved by our estimators are minimax optimal up to universal constants
(Theorem~\ref{thm:lower-bound-conditional}).

\subsection{Related works}

The estimation of discrete probability distributions under information-theoretic losses has been studied in statistics, information theory and machine learning. Early works focused
primarily on asymptotic analyses or expected-risk guarantees. Classical results established consistency and convergence properties for entropy, mutual information and divergence
estimators together with sharp bounds on their expected performance
\cite{paninski2003estimation, antos2001convergence, barron1998minimum}. While these
contributions precisely characterize average statistical behavior, they do not provide control of finite-sample deviations with prescribed confidence.

Sharp minimax rates in expectation under the Kullback--Leibler divergence were later obtained for entropy and divergence estimation
\cite{acharya2015optimal, wu2016minimax, valiant2011estimating}. From a coding-theoretic viewpoint, classical estimators such as the Laplace and Krichevsky--Trofimov estimators
\cite{krichevsky1981performance} achieve optimal expected redundancy. However, these procedures generally exhibit suboptimal concentration properties which lead to additional logarithmic factors when guarantees are required to hold with high probability.

Closer to our high-probability viewpoint, finite-sample concentration of the empirical and add-constant estimators under the Kullback--Leibler divergence has been studied in \cite{agrawal2020finite, mardia2020concentration} and
minimax rates in expectation for learning discrete distributions under KL and related losses were obtained in \cite{kamath2015learning}, see also the survey \cite{canonne2020short}. Our results depart from this line by providing matching high-probability upper and lower bounds in the conditional setting with explicit dependence on the confidence level.

A decisive step toward sharp non-asymptotic guarantees in probability was achieved in \cite{mourtada2026estimation} which developed a finite-sample theory for joint discrete distribution estimation under KL loss. That work established high-probability upper bounds
with optimal dependence on the alphabet size and the confidence level and introduced confidence-dependent smoothing schemes achieving minimax-optimal rates in probability.

The conditional setting remains comparatively less understood. Transferring finite-sample high-probability guarantees from joint to conditional estimation is non-trivial. Indeed, the identity
\[
  \mathrm{KL}(P_{X,Y}, Q_{X,Y})
  = \mathrm{KL}(P_X, Q_X)
  + \E_{P_X}\bigl[\mathrm{KL}(P_{Y|X}, Q_{Y|X})\bigr]
\]
shows that the conditional risk involves an average over the marginal of $X$ which fundamentally alters the behavior of rare events and the construction of least favorable distributions. The classical nonparametric literature on conditional density estimation,
initiated by Rosenblatt \cite{rosenblatt1969conditional}, derives asymptotic or
integrated-risk guarantees
\cite{hyndman1996estimating, chen2000estimation, hansen2004nonparametric}. Parametric and
semiparametric models, such as autoregressive or generalized linear models, admit finite-sample guarantees under structural assumptions
\cite{hansen1994autoregressive, chardon2024finite}. More recent high-dimensional approaches impose additional regularity conditions such as sparsity or manifold structure to obtain
non-asymptotic bounds \cite{izbicki2016nonparametric, fan1996estimation}. In the
continuous-response setting, \cite{bilodeau2023minimax} characterizes minimax rates for conditional density estimation under KL loss via empirical entropy but under smoothness
assumptions on $P_{Y|Z}$ that are not needed in our finite-alphabet setting.
Histogram-based methods, studied in depth in
\cite{devroye2013probabilistic, lugosi1996consistency, nobel1996histogram}, provide a
natural bridge between continuous covariates and finite-alphabet estimation as we formalize
in Section~\ref{sec:histograms}. However, sharp and general-purpose minimax guarantees in probability for conditional distribution estimation under KL loss on finite alphabets remain
scarce. The present work addresses this gap by establishing an exact finite-sample reduction from the conditional KL risk to a joint KL divergence thereby enabling the transfer of
minimax-optimal high-probability guarantees from joint to conditional estimation without incurring additional logarithmic losses.

Conditional estimation under logarithmic loss is also closely connected to sequential prediction on finite alphabets. In this setting, a learner predicts the next symbol of a
sequence under log-loss, and the cumulative excess loss over the best model in a reference class is the regret. For finite-order Markov sources, context-tree weighting
\cite{willems1995context-basic} and related methods \cite{ron1996power} achieve optimal expected regret by mixing conditional distributions across contexts which is structurally related to our conditional estimation problem. Variable-order Markov models \cite{buhlmann1999variable}
further adapt the context depth to the data which yields distribution-dependent guarantees analogous in spirit to our sparse bounds. These works operate in the sequential setting and optimize expected cumulative regret rather than finite-sample KL risk in probability. Our
paper provides a sharp high-probability minimax characterization for the batch conditional estimation problem.

Beyond the sequential setting, conditional estimation under logarithmic loss connects to prediction, classification and universal coding more broadly. Log-loss defines a strictly proper scoring
rule central to statistical decision theory and learning
\cite{grunwald2004game, zhang2004statistical, gneiting2007strictly}. In information theory, universal coding and prediction under log-loss have been studied since
\cite{rissanen1984universal, clarke2002information} where KL divergence arises naturally as
excess description length. More recently, \cite{mourtada2025universal} proposed a geometric framework linking universal coding, intrinsic volumes and statistical learning. Our results
complement this perspective by providing explicit, confidence-dependent and non-asymptotic minimax bounds in the conditional setting.

\subsection{Assumptions and notation}
Throughout the paper, $\mathcal{X}$ and $\mathcal{Y}$ denote finite alphabets with $|\mathcal{X}| \geq 2$ and $|\mathcal{Y}| \geq 2$.
We observe \iid samples $(X_i, Y_i)_{i=1}^n$ drawn from a joint
distribution $P_{X,Y} = P_X \otimes P_{Y\mid X}$. For $(x,y) \in \mathcal{X} \times \mathcal{Y}$, we define the
empirical counts
\[
  N(x,y) := \sum_{i=1}^n \indic{(X_i,Y_i)=(x,y)},
  \qquad
  N(x) := \sum_{y \in \mathcal{Y}} N(x,y).
\]
Probabilities and expectations under the true distribution $P$ are denoted by $\P_P$ and $\E_P$. Given a conditional
distribution $Q_{Y\mid X}$, we define the \emph{conditional KL risk} by
\[
  R(Q_{Y\mid X})
  := \E_{X \sim P_X}\left[
       \mathrm{KL}\left(P_{Y\mid X}, Q_{Y\mid X}\right)
     \right].
\]
This quantity equals the excess log-loss
$\mathcal{L}(Q_{Y\mid X}) - H(Y\mid X)$ over the Bayes risk
\[
  H(Y\mid X)
  := -\E_{(X,Y)\sim P}\left[\log P_{Y\mid X}(Y\mid X)\right]
   = \E_{X \sim P_X}\left[
       -\sum_{y \in \mathcal{Y}} P_{Y\mid X}(y\mid X)
       \log P_{Y\mid X}(y\mid X)
     \right],
\]
as established in Section~\ref{sec:problem}. We denote by
$\widehat{P}_{X,Y}$ a generic estimator of the joint distribution, by $\widehat{P}_X$ its marginal on $\mathcal{X}$ and by
$\widehat{P}_{Y\mid X}$ the associated conditional estimator whenever it is well defined.

\section{Upper bounds}
\label{sec:upper-bounds}
In this section, we derive non-asymptotic high-probability upper bounds
for the estimation of conditional distributions under the Kullback--Leibler loss. We begin by comparing two natural estimation strategies and explaining why a reduction to joint estimation is essential in confidence-dependent regimes
(Section~\ref{sec:joint-vs-classwise}). We then establish a general reduction principle which shows that any joint KL bound immediately yields a bound for the conditional risk (Section~\ref{sec:reduction}), and
apply it to three joint estimators: the classical Laplace estimator, which serves as a baseline (Theorem~\ref{thm:laplace}), a
confidence-dependent estimator that achieves the optimal rate in the
dense regime (Theorem~\ref{thm:confidence-dependent}) and a data-adaptive estimator that attains distribution-dependent guarantees
governed by the effective support size of the joint distribution both in probability and in expectation
(Theorems~\ref{thm:joint-mourtada-sparse} and~\ref{thm:sparse-expectation}).

\subsection{Preliminaries: joint versus class-wise estimation}
\label{sec:joint-vs-classwise}

Before deriving high-probability upper bounds, it is useful to clarify that there are two natural but conceptually distinct strategies for estimating a conditional distribution $P_{Y\mid X}$ on finite alphabets. Although these strategies coincide in some classical
settings, they lead to fundamentally different behaviors in
confidence-dependent regimes.

The first strategy, which is adopted throughout this paper, consists in reducing conditional distribution estimation to joint distribution
estimation under the Kullback--Leibler divergence. Rather than estimating each conditional distribution separately, this approach exploits an exact identity linking the conditional log-loss to a joint Kullback--Leibler divergence, formalized in
Lemma~\ref{thm:conditional-to-joint} below. An important feature of this strategy is that the estimation problem is handled globally at the level of the joint alphabet $\mathcal{X} \times \mathcal{Y}$ whose size is $|\mathcal{X}||\mathcal{Y}|$. Regularization and confidence calibration are therefore performed with respect to the full joint complexity and the conditional structure is recovered only through normalization. This global perspective turns out to be
essential in high-probability regimes.

A second natural strategy consists in estimating the conditional distribution $P_{Y\mid X=x}$ separately for each value
$x \in \mathcal{X}$. For a fixed $x$, one considers the subsample
$\{Y_i : X_i = x\}$ of size
\[
  N_x := \sum_{i=1}^n \indic{X_i = x},
\]
and constructs an estimator of the distribution of $Y$ given $X = x$ based solely on these observations. Repeating this procedure for all $x \in \mathcal{X}$ yields an estimator of the conditional law $P_{Y\mid X}$ that can be viewed as a mapping $x \mapsto \widehat{P}_{Y\mid X=x}$. This class-wise approach decomposes conditional distribution estimation into a collection of problems on the alphabet $\mathcal{Y}$, indexed
by $x$, with random and potentially highly heterogeneous sample sizes
$(N_x)_{x \in \mathcal{X}}$.

This strategy is appealing for its conceptual simplicity and modularity and it is commonly used in practice. However, the randomness and variability of the class sizes $N_x$ play a crucial
role when performance is measured through high-probability guarantees.
In particular, controlling deviations uniformly over $x$ requires a careful calibration of the regularization that cannot be addressed independently within each class.

For the classical Laplace (add-one) estimator, the two strategies
coincide. Estimating the joint distribution on $\mathcal{X} \times \mathcal{Y}$ with additive smoothing and then conditioning yields exactly the same estimator as applying Laplace
smoothing separately within each class. This equivalence follows from the linearity of the additive correction and from the fact that the regularization parameter is fixed and does not depend on the sample size, the confidence level or the class frequencies.

This equivalence, however, is specific to fixed regularization schemes and does not extend to confidence-dependent settings. When the regularization parameter depends on the confidence level $\delta$, the two strategies lead to fundamentally different behaviors. Under the reduction-to-joint strategy, the effective dimension governing
regularization is $|\mathcal{X}||\mathcal{Y}|$ which naturally leads to a smoothing parameter of order $\log(1/\delta)/(|\mathcal{X}||\mathcal{Y}|)$. In contrast, under the class-wise approach, the same reasoning applied within each class leads to a smoothing parameter of order 
$\log(1/\delta)/|\mathcal{Y}|$ which is larger by a factor $|\mathcal{X}|$ than the optimal joint smoothing parameter. Since this parameter must be chosen before observing the class sizes 
$(N_x)_{x \in \mathcal{X}}$, no single value can simultaneously avoid over-regularization for large classes and under-regularization for rare ones which thus leads to a suboptimal rate.

This lack of adaptivity explains why class-wise estimation strategies break down in confidence-dependent regimes. In contrast, the reduction from conditional to joint estimation preserves the correct scaling of the regularization and allows for sharp non-asymptotic high-probability guarantees. For these reasons, the remainder of this section focuses exclusively on estimators constructed through joint estimation and
conditioning.

\subsection{Reduction from conditional to joint estimation}
\label{sec:reduction}

We begin by establishing a fundamental connection between conditional and joint estimation under the KL loss. The following lemma shows that the excess conditional log-loss can be exactly rewritten as a joint KL divergence and that it is always upper bounded by the risk of any joint estimator sharing the same conditional component. This result plays a central role in our analysis as it allows us to transfer high-probability bounds for joint distribution estimation to the conditional setting in a direct and systematic way.

\begin{lemma}[Reduction of the conditional loss to the joint case]
\label{thm:conditional-to-joint}
Let $P_{X,Y} = P_X \otimes P_{Y|X}$ be the true joint distribution on a finite product space $\mathcal{X} \times \mathcal{Y}$ and let $\widehat{P}_{Y|X}$ be any estimator of the conditional law $P_{Y|X}$. Then the excess conditional loss satisfies
\begin{equation}
\label{eq:conditional-loss}
  \mathcal{L}(\widehat{P}_{Y|X}) - \mathcal{L}(P_{Y|X})
  = \mathrm{KL}(P_X \otimes P_{Y|X},\,
               P_X \otimes \widehat{P}_{Y|X}),
\end{equation}
and for any marginal distribution $\widehat{P}_X$ on $\mathcal{X}$,
\begin{equation}
\label{eq:conditional-upper}
  \mathrm{KL}(P_X \otimes P_{Y|X},\,
             P_X \otimes \widehat{P}_{Y|X})
  \leq
  \mathrm{KL}(P_X \otimes P_{Y|X},\,
             \widehat{P}_X \otimes \widehat{P}_{Y|X}).
\end{equation}
\end{lemma}

\begin{proof}
The equality \eqref{eq:conditional-loss} follows directly from the definition $\mathcal{L}(Q_{Y|X})
= \E_{(X,Y) \sim P}[-\log Q_{Y|X}(Y|X)]$,
\[
  \mathcal{L}(\widehat{P}_{Y|X}) - \mathcal{L}(P_{Y|X})
  = \E_{(X,Y) \sim P}\left[
      \log \frac{P_{Y|X}(Y|X)}{\widehat{P}_{Y|X}(Y|X)}
    \right]
  = \mathrm{KL}(P_X \otimes P_{Y|X},\,
               P_X \otimes \widehat{P}_{Y|X}).
\]
To prove \eqref{eq:conditional-upper}, apply the chain rule
\begin{equation}\label{eq:chain-rule-identity}
  \mathrm{KL}(P_X \otimes P_{Y|X},\, \widehat{P}_X \otimes \widehat{P}_{Y|X})
  = \mathrm{KL}(P_X, \widehat{P}_X)
  + \E_{X \sim P_X}\bigl[\mathrm{KL}(P_{Y|X}, \widehat{P}_{Y|X})\bigr]
  = \mathrm{KL}(P_X, \widehat{P}_X) + R(\widehat{P}_{Y|X}).
\end{equation}
Since $\mathrm{KL}(P_X, \widehat{P}_X) \geq 0$, inequality
\eqref{eq:conditional-upper} follows.
\end{proof}

We now apply this reduction to three joint estimators from
\cite{mourtada2026estimation}.

\subsection{High-probability bounds via joint Laplace estimators}
\label{sec:laplace}

We first consider the classical Laplace (add-one) estimator on the joint alphabet $\mathcal{X} \times \mathcal{Y}$. Although simple,
this estimator already yields non-trivial high-probability guarantees
and serves as a useful baseline for conditional distribution estimation.

\begin{theorem}[High-probability bound via joint Laplace estimator]
\label{thm:laplace}
Let $\mathcal{X}, \mathcal{Y}$ be finite alphabets. Assume $(X_i, Y_i)_{i=1}^n$ are \iid from
$P_{X,Y} = P_X \otimes P_{Y|X}$ and let
\[
  \widehat{P}_{X,Y}^{\mathrm{Lap}}(x,y)
  := \frac{N(x,y) + 1}{n + |\mathcal{X}||\mathcal{Y}|}
\]
be the Laplace estimator on $\mathcal{X} \times \mathcal{Y}$ with induced conditional estimator
\[
  \widehat{P}_{Y|X}^{\mathrm{Lap}}(y|x)
  := \frac{\widehat{P}_{X,Y}^{\mathrm{Lap}}(x,y)}{\widehat{P}_X^{\mathrm{Lap}}(x)}.
\]
Then, for any $n \geq 12$, $|\mathcal{X}||\mathcal{Y}| > 2$ and
$\delta \in (e^{-n/6}, e^{-2})$, with probability at least $1 - 4\delta$,
\begin{equation}
\label{eq:conditional-laplace}
  R \bigl(\widehat{P}_{Y|X}^{\mathrm{Lap}}\bigr)
  \leq C
  \frac{|\mathcal{X}||\mathcal{Y}|
        + \log(1/\delta)\log\log(1/\delta)}{n},
\end{equation}
where $C = 1.1 \times 10^5$.
\end{theorem}

\begin{proof}
 The assumptions $n \geq 12$, $|\mathcal{X}||\mathcal{Y}| > 2$ and
$\delta \in (e^{-n/6}, e^{-2})$ ensure that the conditions of
\cite[Thm.~1]{mourtada2026estimation} are satisfied for the alphabet
of size $d =|\mathcal{X}||\mathcal{Y}|$. That result gives, with probability at least $1 - 4\delta$,
\begin{equation}
\label{eq:laplace-joint}
    \mathrm{KL}\bigl(P_{X,Y},\widehat{P}_{X,Y}^{\mathrm{Lap}}\bigr)
  \leq C
  \frac{|\mathcal{X}||\mathcal{Y}|+ \log(1/\delta)\log\log(1/\delta)}{n}.
\end{equation}
The bound \eqref{eq:conditional-laplace} follows immediately from
Lemma~\ref{thm:conditional-to-joint} and \eqref{eq:laplace-joint}.
\end{proof}

While the Laplace estimator provides a baseline guarantee, its dependence on the confidence level $\delta$ is suboptimal in high-probability regimes. This limitation motivates the use of
confidence-dependent smoothing which allows the estimator to adapt explicitly to the desired confidence level and leads to sharper non-asymptotic bounds.

\subsection{Confidence-dependent joint estimators}
\label{sec:confidence-dependent}

We now turn to the confidence-dependent joint estimator proposed by
\cite{mourtada2026estimation} which is specifically designed to optimize high-probability guarantees.

\begin{theorem}[High-probability bound via confidence-dependent
  joint estimator]
\label{thm:confidence-dependent}
Let $\mathcal{X}, \mathcal{Y}$ be finite alphabets. Assume $(X_i, Y_i)_{i=1}^n$ are \iid from $P_{X,Y} = P_X \otimes P_{Y|X}$. For
$\delta \in (e^{-n/6}, e^{-2})$, define
\[
  \widehat{P}_{X,Y}^{(\delta)}(x,y)
  := \frac{N(x,y) + \lambda_\delta}{n+\lambda_\delta|\mathcal{X}||\mathcal{Y}|},
  \qquad
  \lambda_\delta
  := \max\left\{1,\frac{\log(1/\delta)}{|\mathcal{X}||\mathcal{Y}|}\right\},
\]
with induced conditional estimator
\[
  \widehat{P}_{Y|X}^{(\delta)}(y|x)
  := \frac{\widehat{P}_{X,Y}^{(\delta)}(x,y)}{\widehat{P}_X^{(\delta)}(x)}.
\]
Then, for any $n \geq 12$ and $|\mathcal{X}||\mathcal{Y}| > 2$,
with probability at least $1 - 4\delta$,
\begin{equation}
\label{eq:conditional-conf}
  R \bigl(\widehat{P}_{Y|X}^{(\delta)}\big)\leq C\frac{|\mathcal{X}||\mathcal{Y}|
        + \log(|\mathcal{X}||\mathcal{Y}|)\log(1/\delta)}{n}.
\end{equation}
\end{theorem}

\begin{proof}
The proof follows the same structure as that of Theorem~\ref{thm:laplace}. The hypotheses ensure that the conditions of \cite[Thm.~2]{mourtada2026estimation} are satisfied for the alphabet of size $d = |\mathcal{X}||\mathcal{Y}|$ giving,
with probability at least $1 - 4\delta$,
\[
  \mathrm{KL} \bigl(P_{X,Y},\widehat{P}_{X,Y}^{(\delta)}\bigr)
  \leq C\frac{|\mathcal{X}||\mathcal{Y}|+\log(|\mathcal{X}||\mathcal{Y}|)\log(1/\delta)}{n}.
\]
The bound \eqref{eq:conditional-conf} follows from Lemma~\ref{thm:conditional-to-joint}.
\end{proof}

The previous theorem provides a high-probability upper bound with optimal dependence on the alphabet size and the confidence level. We then show, in Section \ref{sec:lower-bounds}, that this rate is minimax optimal up to universal constants.

\subsection{Sparse conditional estimation via joint reduction}
\label{sec:sparse}

In many applications the joint distribution is sparse which means that
only a small fraction of the alphabet is observed in a sample. We now show that the high-probability guarantees of
\cite{mourtada2026estimation} for discrete distributions can be
transferred to conditional estimation through the reduction principle of Lemma~\ref{thm:conditional-to-joint}.

The following quantities were introduced in \cite{mourtada2026estimation} where they are used to characterize the complexity of joint discrete distributions. We show that they admit an exact decomposition that is naturally suited to conditional distribution estimation.

\begin{fact}[Effective support size {\cite[Def.~1]{mourtada2026estimation}}]
\label{fact:Sn}
Let $\mathcal{X}, \mathcal{Y}$ be finite alphabets and let $P_{X,Y}$
be a distribution on $\mathcal{X} \times \mathcal{Y}$. For $n \geq 1$,  define
\[
  S_n(P_{X,Y})
  := \sum_{(x,y) \in \mathcal{X} \times \mathcal{Y}}
     \min\bigl(n P_{X,Y}(x,y), 1\bigr).
\]
Then
\[
  S_n(P_{X,Y})
  = \sum_{x \in \mathcal{X}} \sum_{y \in \mathcal{Y}}
    \min\bigl(n P_X(x) P_{Y|X}(y|x), 1\bigr)
  = \sum_{x \in \mathcal{X}}
    S_{n P_X(x)}\bigl(P_{Y|X}(\cdot|x)\bigr),
\]
where for any distribution $Q$ on $\mathcal{Y}$ and any $m > 0$
(not necessarily an integer),
\[
  S_m(Q) := \sum_{y \in \mathcal{Y}} \min\bigl(m Q(y), 1\bigr).
\]
\end{fact}

\begin{fact}[Effective missing support size
  {\cite[Def.~2]{mourtada2026estimation}}]
\label{fact:Sno}
Define
\[
  S_n^\circ(P_{X,Y})
  := \sum_{(x,y) \in \mathcal{X} \times \mathcal{Y}}
     \min\bigl(n P_{X,Y}(x,y),
                 e^{1 - n P_{X,Y}(x,y)}\bigr).
\]
Then
\[
  S_n^\circ(P_{X,Y})
  = \sum_{x \in \mathcal{X}} \sum_{y \in \mathcal{Y}}
    \min\bigl(n P_X(x) P_{Y|X}(y|x),
                e^{1 - n P_X(x) P_{Y|X}(y|x)}\bigr)
  = \sum_{x \in \mathcal{X}}
    S_{n P_X(x)}^\circ\bigl(P_{Y|X}(\cdot|x)\bigr),
\]
where for any distribution $Q$ on $\mathcal{Y}$ and any $m > 0$
(not necessarily an integer),
\[
  S_m^\circ(Q)
  := \sum_{y \in \mathcal{Y}}
     \min\bigl(m Q(y), e^{1 - m Q(y)}\bigr).
\]
\end{fact}

\begin{theorem}[Sparse high-probability bound via joint estimator]
\label{thm:joint-mourtada-sparse}
Let $\mathcal{X}, \mathcal{Y}$ be finite alphabets. Assume $(X_i, Y_i)_{i=1}^n$ are \iid from $P_{X,Y} = P_X \otimes P_{Y|X}$. Let
\[
  N(x,y) := \sum_{i=1}^n \indic{(X_i,Y_i) = (x,y)},
  \qquad
  D_n := \sum_{x,y} \indic{N(x,y) \geq 1},
\]
and define the joint add-$\lambda$ estimator and its induced conditional estimator by
\[
  \widehat{P}_{X,Y}(x,y)
  := \frac{N(x,y) + \lambda}{n + \lambda|\mathcal{X}||\mathcal{Y}|},
  \qquad
  \widehat{P}_{Y|X}(y|x)
  := \frac{\widehat{P}_{X,Y}(x,y)}{\widehat{P}_X(x)},
  \qquad
  \lambda := \frac{D_n}{|\mathcal{X}||\mathcal{Y}|}.
\]
Let $\delta \in (e^{-n/6}, e^{-2})$. Then for any $n \geq 12$ and
$|\mathcal{X}||\mathcal{Y}| > 2$, with probability at least
$1 - 14\delta$,
\[
  R \bigl(\widehat{P}_{Y|X}\bigr)
  \leq C
  \frac{
    S_n(P_{X,Y}) + S_n^\circ(P_{X,Y})\log\Bigl(\frac{e|\mathcal{X}||\mathcal{Y}|}{S_n(P_{X,Y})}\Bigr)
    + \max\bigl\{\log(|\mathcal{X}||\mathcal{Y}|),
    \log\log(1/\delta)\bigr\} \log(1/\delta)
  }{n}.
\]
Moreover, the estimator $\widehat{P}_{Y|X}^{(\delta)}$ constructed
with
\[
  \lambda_\delta
  := \frac{\max\{D_n, \log(1/\delta)\}}{|\mathcal{X}||\mathcal{Y}|}
\]
satisfies, with probability at least $1 - 14\delta$,
\[
  R \bigl(\widehat{P}_{Y|X}^{(\delta)}\bigr)
  \leq C
  \frac{
    S_n(P_{X,Y}) + S_n^\circ(P_{X,Y})\log\Bigl(\frac{e|\mathcal{X}||\mathcal{Y}|}{S_n(P_{X,Y})}\Bigr)
    + \log(|\mathcal{X}||\mathcal{Y}|)\log(1/\delta)
  }{n}.
\]
\end{theorem}

\begin{proof}
Let $d := |\mathcal{X}||\mathcal{Y}|$. We apply Theorem~5 of
\cite{mourtada2026estimation} to the joint distribution $P_{X,Y}$ on
an alphabet of size $d$, with $\lambda = D_n/d$ as defined in the
theorem statement. For $n \geq 12$, $d \geq 3$ and
$\delta \in (e^{-n/6}, e^{-2})$ that result gives, with probability
at least $1 - 14\delta$,
\begin{equation}
\label{eq:sparse-joint-hp}
  \mathrm{KL}(P_{X,Y}, \widehat{P}_{X,Y})
  \leq C
  \frac{
    S_n(P_{X,Y}) + S_n^\circ(P_{X,Y})
    \log\Bigl(\frac{ed}{S_n(P_{X,Y})}\Bigr)
    + \max\bigl\{\log d, \log\log(1/\delta)\bigr\}\log(1/\delta)
  }{n}.
\end{equation}
By Lemma~\ref{thm:conditional-to-joint},
\begin{equation}
\label{eq:reduction-ineq}
  R(\widehat{P}_{Y|X})
  = \E_{X \sim P_X}\bigl[
      \mathrm{KL}(P_{Y|X}, \widehat{P}_{Y|X})
    \bigr]
  \leq \mathrm{KL}(P_{X,Y}, \widehat{P}_{X,Y}).
\end{equation}
Combining \eqref{eq:sparse-joint-hp} and \eqref{eq:reduction-ineq}
yields the first claim.

For the confidence-dependent version, Theorem~5 of
\cite{mourtada2026estimation} with $\lambda_\delta = \max\{D_n,
\log(1/\delta)\}/d$ gives, with probability at least $1 - 14\delta$,
\[
  \mathrm{KL}(P_{X,Y}, \widehat{P}_{X,Y}^{(\delta)})
  \leq C\,
  \frac{
    S_n(P_{X,Y}) + S_n^\circ(P_{X,Y})\log\Bigl(\frac{ed}{S_n(P_{X,Y})}\Bigr)
    + \log(d)\,\log(1/\delta)
  }{n}.
\]
Applying \eqref{eq:reduction-ineq} to $\widehat{P}^{(\delta)}$ yields
the second bound.
\end{proof}

We complement the previous high-probability bound with an expected-risk
guarantee showing that adaptivity holds also in expectation with rates governed by the effective support size. This result is a direct corollary of Proposition~2 of \cite{mourtada2026estimation} via the reduction of Lemma~\ref{thm:conditional-to-joint}.

\begin{theorem}[Expected sparse conditional risk bound]
\label{thm:sparse-expectation}
Let $\mathcal{X}, \mathcal{Y}$ be finite alphabets. Assume
$(X_i, Y_i)_{i=1}^n$ are \iid from
$P_{X,Y} = P_X \otimes P_{Y|X}$. Let
\[
  N(x,y) := \sum_{i=1}^n \indic{(X_i,Y_i) = (x,y)},
  \qquad
  D_n := \sum_{x,y} \indic{N(x,y) \geq 1},
\]
and define
\[
  \widehat{P}_{X,Y}(x,y)
  := \frac{N(x,y) + \lambda}{n + \lambda|\mathcal{X}||\mathcal{Y}|},
  \qquad
  \widehat{P}_{Y|X}(y|x)
  := \frac{\widehat{P}_{X,Y}(x,y)}{\widehat{P}_X(x)},
  \qquad
  \lambda := \frac{D_n}{|\mathcal{X}||\mathcal{Y}|}.
\]
Then for any $n \geq 2$ and $|\mathcal{X}||\mathcal{Y}| \geq 2$,
\[
  \E\left[R(\widehat{P}_{Y|X})\right]
  \leq
  \frac{
    C_1 S_n(P_{X,Y})
    + C_2 S_{n/2}^\circ(P_{X,Y})
\log\Bigl(\frac{e|\mathcal{X}||\mathcal{Y}|}{S_{n/2}^\circ(P_{X,Y})}\Bigr)
  }{n+1},
\]
for universal constants $C_1, C_2 > 0$.
\end{theorem}

\begin{proof}
Let $d := |\mathcal{X}||\mathcal{Y}|$. Applying Proposition~2 of
\cite{mourtada2026estimation} to $P_{X,Y}$ on an alphabet of size $d$
yields
\begin{equation}
\label{eq:sparse-joint-exp}
  \E\left[\mathrm{KL}(P_{X,Y}, \widehat{P}_{X,Y})\right]
  \leq
  \frac{
    2.4 S_n(P_{X,Y})
    + 2 S_{n/2}^\circ(P_{X,Y})
      \log\Bigl(\frac{ed}{S_{n/2}^\circ(P_{X,Y})}\Bigr)
  }{n+1}.
\end{equation}
Taking expectations in \eqref{eq:reduction-ineq} and combining with \eqref{eq:sparse-joint-exp} yields the claim.
\end{proof}

Together, the previous results provide a complete picture of the achievable rates for conditional distribution estimation in sparse settings under both
high-probability and expected-risk guarantees.

\subsection{Application to histogram predictors}
\label{sec:histograms}

We now describe a concrete setting that motivates the estimation problem studied in this paper and illustrates the scope of our results beyond the purely discrete setup. Suppose the covariate takes values in an abstract measurable space $\mathcal{Z}$, and that $Y$ takes
values in a finite alphabet $\mathcal{Y}$. One observes \iid pairs $(Z_i, Y_i)_{i=1}^n$ drawn from a joint distribution $P_{Z,Y} = P_Z \otimes P_{Y|Z}$ and the goal is to predict
$Y$ given $Z$ under the log-loss.

Let $\mathcal{P} = \{A_1, \ldots, A_k\}$ be a measurable partition of $\mathcal{Z}$ into $k$
cells and define the discretization map
\[
  \phi : \mathcal{Z} \to \mathcal{X}, \qquad \phi(z) := x \quad \text{if } z \in A_x,
\]
where $\mathcal{X} := \{1, \ldots, k\}$. Setting $X := \phi(Z)$, one obtains a discrete covariate taking values in $\mathcal{X}$ with induced joint distribution $P_{X,Y} = P_X
\otimes P_{Y|X}$ where $P_X = P_Z \circ \phi^{-1}$ and
\[
  P_{Y|X}(y \mid x)
  := P_{Y|Z}(y \mid Z \in A_x)
  = \frac{P_{Z,Y}(A_x \times \{y\})}{P_Z(A_x)},
  \qquad x \in \mathcal{X},\; y \in \mathcal{Y}.
\]
A histogram predictor is any predictor of $Y$ given $Z$ that depends on $Z$ only
through the cell $\phi(Z)$, that is, a predictor of the form $z \mapsto Q_{Y|X}(\cdot \mid \phi(z))$ for some conditional distribution $Q_{Y|X}$ on $\mathcal{Y}$ given $\mathcal{X}$.
Histogram predictors constitute one of the oldest and most well-studied classes of nonparametric estimators. We refer to \cite{devroye2013probabilistic} for a thorough treatment and to \cite{lugosi1996consistency, nobel1996histogram} for consistency results under data-dependent partitions. A key feature of our setting is that $Y$ is discrete so that the histogram reduces to a probability mass function on $\mathcal{Y}$ for each cell and
the natural loss is the log-loss rather than a squared or integrated error. This contrasts with the continuous-response setting studied in \cite{bilodeau2023minimax} where minimax
rates for conditional density estimation under KL loss are characterized via empirical entropy of the conditional density class.

For any measurable predictor $Q_{Y|Z}$ of $Y$ given $Z$, we recall that its expected log-loss and excess risk over the Bayes predictor $P_{Y|Z}$ are
\[
  L(Q_{Y|Z}) := \E_{(Z,Y)\sim P}\bigl[-\log Q_{Y|Z}(Y\mid Z)\bigr],
  \qquad
  R(Q_{Y|Z}) := L(Q_{Y|Z}) - H(Y \mid Z),
\]
where $H(Y \mid Z) := -\E_{(Z,Y)\sim P}[\log P_{Y|Z}(Y\mid Z)]$ is the conditional entropy equal to the minimal achievable expected log-loss. With a slight abuse of notation, the symbol $R$ denotes here the excess
log-loss of a predictor of $Y$ given $Z$ and, as in the rest of the paper,
the conditional KL risk of an estimator of $P_{Y|X}$. Corollary~\ref{cor:histogram_estimator}
shows that the two coincide for histogram predictors. Likewise, $L(\cdot)$ is
the expected log-loss on $\mathcal{Z}\times\mathcal{Y}$ to be distinguished
from $\mathcal{L}(\cdot)$ on $\mathcal{X}\times\mathcal{Y}$. The following proposition shows that, within the class of histogram predictors, the Bayes-optimal predictor is exactly $P_{Y|X}$ and that the corresponding Bayes risk equals $H(Y \mid X)$.

\begin{proposition}[Bayes risk of histogram prediction]
\label{prop:histogram_bayes}
Let $\mathcal{P} = \{A_1, \ldots, A_k\}$ be a measurable partition of $\mathcal{Z}$ and let $\phi : \mathcal{Z} \to \mathcal{X}$ be the associated discretization map with $|\mathcal{X}|= k$. Then,
\[
  \inf_{Q_{Y|X}}  L\bigl(Q_{Y|X} \circ \phi\bigr) = H(Y \mid X),
\]
where the infimum is over all conditional distributions $Q_{Y|X}$ on $\mathcal{Y}$ given $\mathcal{X}$ and is achieved uniquely \textup{(}up to $P_X$-a.s.\ equality\textup{)} by
$Q_{Y|X} = P_{Y|X}$.
\end{proposition}

\begin{proof}
For any conditional distribution $Q_{Y|X}$ on $\mathcal{Y}$ given $\mathcal{X}$,
\[
  L(Q_{Y|X} \circ \phi)
  = \E_{(Z,Y)\sim P}\bigl[-\log Q_{Y|X}(Y \mid \phi(Z))\bigr]
  = \E_{(X,Y)\sim P_{X,Y}}\bigl[-\log Q_{Y|X}(Y \mid X)\bigr],
\]
which is exactly the expected log-loss $\mathcal{L}(Q_{Y|X})$ of $Q_{Y|X}$ under the joint distribution $P_{X,Y}$. By strict properness of the log-loss (Section~\ref{sec:problem}), this quantity is minimized uniquely by $Q_{Y|X} = P_{Y|X}$, $P_X$-almost surely, with minimal value $L(P_{Y|X} \circ \phi) = H(Y \mid X)$.
\end{proof}

Note that $H(Y \mid X) \geq H(Y \mid Z)$ since coarsening $Z$ to its cell $\phi(Z)$ reduces information. Thus $H(Y \mid X)$ is the Bayes risk within the class of histogram predictors and the excess risk below measures performance relative to the best histogram rather than the oracle $P_{Y|Z}$.

The following corollary shows that any estimator $\widehat{P}_{Y|X}$ of the discrete conditional distribution $P_{Y|X}$ can be lifted to a histogram predictor of $Y$ given $Z$ by composing with $\phi$ without any increase in excess risk. It further shows that our
minimax bounds apply directly to this setting.

\begin{corollary}[Excess risk of histogram estimators]
\label{cor:histogram_estimator}
Let $\widehat{P}_{Y|X}$ be any estimator of $P_{Y|X}$ based on the sample $(X_i,
Y_i)_{i=1}^n = (\phi(Z_i), Y_i)_{i=1}^n$. Define the histogram estimator
\[
  \widehat{Q}_{Y|Z}(y \mid z) := \widehat{P}_{Y|X}(y \mid \phi(z)),
  \qquad z \in \mathcal{Z},\; y \in \mathcal{Y}.
\]
Then
\[
  L(\widehat{Q}_{Y|Z}) - H(Y \mid X) = R(\widehat{P}_{Y|X}),
\]
where $R(\widehat{P}_{Y|X}) = \E_{X \sim P_X}[\mathrm{KL}(P_{Y|X},
\widehat{P}_{Y|X})]$ is the conditional KL risk of $\widehat{P}_{Y|X}$. In particular, the bounds of Theorems~\ref{thm:laplace}, \ref{thm:confidence-dependent}, \ref{thm:joint-mourtada-sparse} and~\ref{thm:sparse-expectation} applied to $\widehat{P}_{Y|X}$ yield high-probability and expected-risk bounds on $L(\widehat{Q}_{Y|Z}) - H(Y \mid X)$ with $|\mathcal{X}||\mathcal{Y}|$
\textup{(}$= k|\mathcal{Y}|$\textup{)} as the effective complexity parameter.
\end{corollary}

\begin{proof}
By definition of $\widehat{Q}_{Y|Z}$ and the computation in the proof of
Proposition~\ref{prop:histogram_bayes},
\[
  L(\widehat{Q}_{Y|Z})
  = \E_{(X,Y)\sim P_{X,Y}}\bigl[-\log \widehat{P}_{Y|X}(Y \mid X)\bigr]
  = \mathcal{L}(\widehat{P}_{Y|X}).
\]
Since $H(Y \mid X) = \mathcal{L}(P_{Y|X})$ is the Bayes risk of $\widehat{P}_{Y|X}$ as an estimator on the discrete problem (Proposition~\ref{prop:histogram_bayes}), the identity follows. The stated bounds are a direct consequence of Theorems~\ref{thm:laplace}--\ref{thm:sparse-expectation}.
\end{proof}

\begin{remark}[Bias-variance decomposition]
The total excess prediction risk over the oracle $P_{Y|Z}$ decomposes as
\[
  L(\widehat{Q}_{Y|Z}) - H(Y \mid Z)
  = \underbrace{R(\widehat{P}_{Y|X})}_{\text{estimation error}}
  +\; \underbrace{H(Y \mid X) - H(Y \mid Z)}_{\text{approximation error}}.
\]
The estimation error is controlled by our bounds and scales as
$(|\mathcal{X}||\mathcal{Y}| + \log(|\mathcal{X}||\mathcal{Y}|)\log(1/\delta))/n$, consistent
with the $|\mathcal{X}|(|\mathcal{Y}| - 1)$ free parameters of the histogram model. The approximation error is a property of the partition $\mathcal{P}$ alone and decreases as $\mathcal{P}$ is refined. The minimax lower bound of Theorem~\ref{thm:lower-bound-conditional} shows that no histogram
estimator can reduce the estimation error below the order $(|\mathcal{X}||\mathcal{Y}| +
\log(|\mathcal{X}||\mathcal{Y}|)\log(1/\delta))/n$, for any fixed partition.
\end{remark}

\section{Lower bounds}
\label{sec:lower-bounds}

In this section, we derive minimax lower bounds in probability for the estimation
of conditional distributions under the Kullback--Leibler loss. While upper bounds follow from a reduction to joint estimation, establishing matching lower bounds requires new constructions specific to the conditional setting.

\subsection{Preliminaries and intuition for conditional lower bounds}

At first sight, one might expect conditional estimation to be strictly easier than joint estimation. Indeed, fixing $X$ to be a Dirac reduces the problem to estimating a single distribution on $\mathcal Y$ which yields a lower bound involving only $\log|\mathcal Y|$. This argument suggests that the correct deviation term should depend solely on the size of the conditional alphabet.
Following this line of reasoning, and by analogy with classical high-probability lower bounds for discrete distribution estimation, a naive guess for the minimax rate in probability would be
\[
\frac{|\mathcal X||\mathcal Y|+
\log(|\mathcal Y|)\log(1/\delta)}{n}.
\]
In this view, the factor \(|\mathcal X|\) only contributes through the
dimension-dependent term while the confidence-dependent term would scale with \(\log(|\mathcal Y|)\) thus reflecting the estimation of a conditional distribution on \(\mathcal Y\) for each value of \(X\).

However, the upper bounds derived in the previous section show that this naive
intuition is overly optimistic. Using a reduction to joint estimation, we constructed conditional estimators that satisfy, with high probability,
\[
 \E_{X \sim P_X}[\mathrm{KL}(P_{Y|X}, 
\widehat P_{Y|X})]
\lesssim
\frac{|\mathcal X||\mathcal Y|
+
\log(|\mathcal X||\mathcal Y|)\log(1/\delta)}{n}.
\]
This bound exhibits a confidence-dependent term involving
\(\log(|\mathcal X||\mathcal Y|)\) which is strictly larger than
\(\log(|\mathcal Y|)\) whenever \(|\mathcal X|>1\).
At this stage, it is not clear whether this dependence is intrinsic to the
conditional estimation problem or rather an artifact of the reduction to joint estimation used in the analysis.

To clarify this point, it is instructive to consider a simple construction that
already rules out a confidence-dependent term involving only \(\log(|\mathcal Y|)\). Even in the binary case \(|\mathcal Y|=2\), a dependence on
\(\log|\mathcal X|\) is unavoidable.
More precisely, one can construct conditional distributions for which, with
probability of order \(\delta\), the observed sample does not reveal which value of \(X\) carries a rare but nonzero conditional mass. On such events, any estimator unable to identify the rare class from the data 
must assign similar conditional laws across all classes which leads to a conditional Kullback--Leibler loss of order
\(\log|\mathcal X|\log(1/\delta)/n\).
This preliminary argument already shows that the naive lower bound based on
\(\log(|\mathcal Y|)\) cannot be tight in general.

The main result of this section strengthens this observation by showing that the correct minimax lower bound in probability necessarily involves a
\(\log(|\mathcal X||\mathcal Y|)\) factor. From a statistical perspective, the dependence on $|\mathcal X||\mathcal Y|$ in the dimension term is not surprising. Indeed, a conditional distribution on $\mathcal Y$ given $\mathcal X$ is specified by
$|\mathcal X|(|\mathcal Y|-1)$ free parameters whereas a joint distribution on $\mathcal X\times\mathcal Y$ has $|\mathcal X||\mathcal Y|-1$ parameters.
Since these quantities are of the same order, one naturally expects the
dimension-dependent contribution to scale as $|\mathcal X||\mathcal Y|/n$
just as in joint distribution estimation.

By contrast, the dependence of the deviation term on
$\log(|\mathcal X||\mathcal Y|)$ is far less obvious. Unlike dimension terms, deviation terms are not governed by parameter counting arguments but rather by the difficulty of controlling rare events. In principle, one might expect the deviation behavior to depend only on the size of the conditional alphabet $\mathcal Y$ since the loss is defined through conditional distributions.
Showing that the full joint alphabet size must appear in this term is therefore non-trivial and constitutes the main difficulty of the lower-bound analysis.

Although the final rate coincides with the minimax rate for joint distribution
estimation, the proof of the lower bound in the conditional setting is not a
direct consequence of existing results.
In the joint case, high-probability lower bounds are typically obtained using
simple constructions based on distributions supported on two points
\cite{mourtada2026estimation}.
Such constructions exploit the difficulty of detecting a single rare symbol and are sufficient to generate the \(\log(d)\log(1/\delta)\) term.
In the conditional setting, however, these two-point constructions are no longer adequate. Since the risk involves an average over the values of \(X\), distributions concentrated on a single pair \((x,y)\) do not produce a non-trivial conditional loss.
Establishing sharp lower bounds therefore requires the construction of more structured families of joint distributions in which the conditional laws vary across both \(\mathcal X\) and \(\mathcal Y\).

The proof of the minimax lower bound in probability thus relies on two
complementary arguments. The first one yields a dimension-dependent lower bound of order \(|\mathcal X||\mathcal Y|/n\) which holds with high probability in a suitable regime of the confidence level.
The second one isolates the explicit dependence on the confidence parameter
\(\delta\) and shows that a term of order
\(\log(|\mathcal X||\mathcal Y|)\log(1/\delta)/n\) is unavoidable.
Combining these two results leads to the minimax lower bound in probability stated
in Theorem~\ref{thm:lower-bound-conditional} which matches the upper bound established previously. We now formalize these insights and state the minimax lower bound in probability.

\subsection{Main results}

In this section, we establish a minimax lower bound in probability for the conditional KL risk. This result shows that the dependence on
$\log(|\mathcal X||\mathcal Y|)$ exhibited by the confidence-dependent estimator is unavoidable.

\begin{theorem}[Minimax lower bound in probability for conditional
  distribution estimation]
\label{thm:lower-bound-conditional}
There exist universal constants $C_0, C_1, c_1, c_2 > 0$ for which the following
holds. Let $\mathcal{X}$ and $\mathcal{Y}$ be finite sets with $|\mathcal{X}| \geq C_1$
and $|\mathcal{Y}| \geq C_0$. Suppose $n \geq |\mathcal{X}||\mathcal{Y}|$ and set
\[
   m^\ast := 1 + \frac{e}{4}|\mathcal{X}|^{1/4}\log|\mathcal{X}|,
  \qquad
    \delta_{\min} := \max\Bigl\{\bigl(1-\frac{1}{2|\mathcal{X}|}\bigr)^{n}, 
\bigl(4m^\ast/|\mathcal{X}|\bigr)^{8/7}\Bigr\}.
\]
Then, for any $\delta \in [\delta_{\min}, \frac{1}{2})$ and any estimator
$\widehat{P}_{Y|X}$ based on $n$ \iid samples, there exists a joint distribution
$P$ on $\mathcal{X}\times\mathcal{Y}$ such that
\[
  \P_P\left(
    R(\widehat{P}_{Y|X})\geq c_1\left(
      \frac{|\mathcal{X}||\mathcal{Y}|}{n}+\frac{\log(|\mathcal{X}||\mathcal{Y}|)\log(1/\delta)}{n}
    \right)
  \right)
  \geq c_2\delta.
\]
\end{theorem}

The proof of Theorem~\ref{thm:lower-bound-conditional} relies on two complementary lower bounds. The first one captures the dimension-dependent contribution. The second one highlights the explicit dependence on the confidence
parameter $\delta$. We begin with the dimension-dependent contribution.

\begin{lemma}[Dimension-dependent lower bound]
\label{lem:dimension-lower-bound}
Let $\mathcal{X}$ and $\mathcal{Y}$ be finite sets. There exist universal constants $c_1, c_2, C > 0$ such that, for any estimator $\widehat{P}_{Y|X}$ based on $n$ \iid samples, there exists
a joint distribution $P$ on $\mathcal{X} \times \mathcal{Y}$ such that,
provided $|\mathcal{Y}| \geq C$ and $n \geq |\mathcal{X}||\mathcal{Y}|$,
\[
  \P_P\left(
    R(\widehat{P}_{Y|X})
    \geq c_1\frac{|\mathcal{X}||\mathcal{Y}|}{n}\right)
  \geq
  1 -7\exp\left(-c_2\frac{|\mathcal{X}||\mathcal{Y}|}{\log|\mathcal{X}|}
  \right).
\]
\end{lemma}

\begin{proof}
Let $\widehat{P}_{Y|X}$ be the
arbitrary conditional estimator for which we want a lower bound. Let
$\widehat{P}_X$ be a marginal estimator achieving the high-probability upper bound
of \cite[Thm.~1]{mourtada2026estimation}. From these two we form the joint estimator
\[
  \widehat{P}_{X,Y} := \widehat{P}_X \otimes \widehat{P}_{Y|X},
  \qquad
  \widehat{P}_{X,Y}(x,y) = \widehat{P}_X(x)\widehat{P}_{Y|X}(y \mid x).
\]
 By the chain rule for the
Kullback--Leibler divergence (equation~\eqref{eq:chain-rule-identity} in
Lemma~\ref{thm:conditional-to-joint}), for every joint law
$P_{X,Y} = P_X \otimes P_{Y|X}$,
\[
  R(\widehat{P}_{Y|X})
  = \mathrm{KL}(P_{X,Y}, \widehat{P}_{X,Y}) - \mathrm{KL}(P_X, \widehat{P}_X).
\]
Applying \cite[Thm.~3]{mourtada2026estimation} to the joint estimator
$\widehat{P}_{X,Y} = \widehat{P}_X \otimes \widehat{P}_{Y|X}$ yields a universal
constant $c_{\mathrm{J}} = 1/4600$ and a joint distribution $P_{X,Y}$ on
$\mathcal{X} \times \mathcal{Y}$ such that
\begin{equation}
\label{eq:joint-lower}
  \P_P\left(
    \mathrm{KL}(P_{X,Y}, \widehat{P}_{X,Y})
    \geq c_{\mathrm{J}} \frac{|\mathcal{X}||\mathcal{Y}|}{n}
  \right)
  \geq 1 - 3\exp\left(-\frac{|\mathcal{X}||\mathcal{Y}|}{3000}\right).
\end{equation}
Set $C_{\mathrm{M}} := 11000$ and
\begin{equation}
\label{eq:delta0}
  \delta_0
  := \exp\left(
       -\frac{c_{\mathrm{J}}}{4C_{\mathrm{M}}}
       \frac{|\mathcal{X}||\mathcal{Y}|}{\log|\mathcal{X}|}
     \right).
\end{equation}
We first check that \cite[Thm.~1]{mourtada2026estimation} applies to $P_X$ at confidence level $\delta_0$ \ie that $\delta_0 \in (e^{-n/6}, e^{-2})$. Since $|\mathcal{X}| \geq 2$, $|\mathcal{Y}| \geq C$ and $c_{\mathrm{J}}/(4C_{\mathrm{M}}) < 1$, we have $\log(1/\delta_0) = \frac{c_{\mathrm{J}}}{4C_{\mathrm{M}}} \frac{|\mathcal{X}||\mathcal{Y}|}{\log|\mathcal{X}|} \geq 2$ for $C$ large enough so $\delta_0 \leq e^{-2}$. Moreover, using $n \geq |\mathcal{X}||\mathcal{Y}|$ and $\log|\mathcal{X}| \geq \log 2$,
\[
  \log(1/\delta_0)
  = \frac{c_{\mathrm{J}}}{4C_{\mathrm{M}}} \frac{|\mathcal{X}||\mathcal{Y}|}{\log|\mathcal{X}|}
  \leq \frac{c_{\mathrm{J}}}{4C_{\mathrm{M}}\log 2} |\mathcal{X}||\mathcal{Y}|
  \leq \frac{c_{\mathrm{J}}}{4C_{\mathrm{M}}\log 2} n
  \leq \frac{n}{6},
\]
since $\frac{c_{\mathrm{J}}}{4C_{\mathrm{M}}\log 2} = \frac{1}{4600 \cdot 4 \cdot 11000 \cdot \log 2} \ll \frac{1}{6}$. Hence $\delta_0 \in (e^{-n/6}, e^{-2})$.
\\
By \cite[Thm.~1]{mourtada2026estimation} applied to the estimator $\widehat{P}_X$
under the law whose $X$-marginal is that of the distribution $P_{X,Y}$ constructed
above at confidence
level $\delta_0$, with probability at least $1 - 4\delta_0$,
\begin{equation}
\label{eq:marginal-upper}
  \mathrm{KL}(P_X, \widehat{P}_X)
  \leq C_{\mathrm{M}}
  \frac{|\mathcal{X}| + \log|\mathcal{X}|\log(1/\delta_0)}{n}
  \leq \frac{c_{\mathrm{J}}}{2}
  \frac{|\mathcal{X}||\mathcal{Y}|}{n},
\end{equation}
where the last inequality uses, on the one hand, $|\mathcal{Y}| \geq 4C_{\mathrm{M}}/c_{\mathrm{J}}$ which gives $C_{\mathrm{M}}|\mathcal{X}|/n \leq
(c_{\mathrm{J}}/4) |\mathcal{X}||\mathcal{Y}|/n$ and, on the other hand, the definition \eqref{eq:delta0} which gives
$C_{\mathrm{M}}\log|\mathcal{X}|\cdot\log(1/\delta_0)/n =
(c_{\mathrm{J}}/4) |\mathcal{X}||\mathcal{Y}|/n$. By the chain-rule identity~\eqref{eq:chain-rule-identity},
\begin{equation}
\label{eq:chain-rule-lb}
  R(\widehat{P}_{Y|X})
  = \mathrm{KL}(P_{X,Y}, \widehat{P}_{X,Y})- \mathrm{KL}(P_X, \widehat{P}_X).
\end{equation}
Define the event
\[
  \mathcal{E}
  := \left\{
       \mathrm{KL}(P_{X,Y}, \widehat{P}_{X,Y})
       \geq c_{\mathrm{J}} \frac{|\mathcal{X}||\mathcal{Y}|}{n}
     \right\}
     \cap
     \left\{
       \mathrm{KL}(P_X, \widehat{P}_X)
       \leq \frac{c_{\mathrm{J}}}{2} 
       \frac{|\mathcal{X}||\mathcal{Y}|}{n}
     \right\}.
\]
On $\mathcal{E}$, combining \eqref{eq:chain-rule-lb} with the definition of $\mathcal{E}$ gives
\begin{equation}
\label{eq:conditional-final}
  R(\widehat{P}_{Y|X})
  \geq c_{\mathrm{J}} \frac{|\mathcal{X}||\mathcal{Y}|}{n}
       - \frac{c_{\mathrm{J}}}{2} \frac{|\mathcal{X}||\mathcal{Y}|}{n}
  = \frac{c_{\mathrm{J}}}{2} \frac{|\mathcal{X}||\mathcal{Y}|}{n}.
\end{equation}
By \eqref{eq:joint-lower}, \eqref{eq:marginal-upper} and taking a union bound,
\begin{equation}
\label{eq:proba-E}
  \P_P(\mathcal{E})
  \geq 1
  - 3\exp\left(-\frac{|\mathcal{X}||\mathcal{Y}|}{3000}\right)
  - 4\delta_0.
\end{equation}
We now bound the two error terms. Set
\[
  a := \frac{c_{\mathrm{J}}}{8C_{\mathrm{M}}}
       \frac{|\mathcal{X}||\mathcal{Y}|}{\log|\mathcal{X}|},
\]
so that $\delta_0 = e^{-2a}$ by definition \eqref{eq:delta0}.
We claim that $|\mathcal{X}||\mathcal{Y}|/3000 \geq a$, \ie
\[
  \frac{1}{3000} \geq \frac{c_{\mathrm{J}}}{8C_{\mathrm{M}}\log|\mathcal{X}|},
  \quad\text{i.e.}\quad
  8C_{\mathrm{M}}\log|\mathcal{X}| \geq 3000 c_{\mathrm{J}}.
\]
With $C_{\mathrm{M}} = 11000$, $c_{\mathrm{J}} = 1/4600$ and
$|\mathcal{X}| \geq 2$, the left-hand side satisfies
$8 \times 11000 \times \log 2 \approx 60984$ while the right-hand side
equals $3000/4600 \approx 0.652$ so the inequality holds. Therefore,
$3\exp(-|\mathcal{X}||\mathcal{Y}|/3000) \leq 3e^{-a}$ and
\eqref{eq:proba-E} gives
\[
  \P_P(\mathcal{E})
  \geq 1 - 3e^{-a} - 4e^{-2a}
  \geq 1 - 7e^{-a}.
\]
Substituting back $a = \frac{c_{\mathrm{J}}}{8C_{\mathrm{M}}}
\frac{|\mathcal{X}||\mathcal{Y}|}{\log|\mathcal{X}|}$ and setting
$c_2 := c_{\mathrm{J}}/(8C_{\mathrm{M}}) > 0$, we obtain
\[
  \P_P(\mathcal{E})
  \geq 1 - 7\exp\left(
    -c_2 \frac{|\mathcal{X}||\mathcal{Y}|}{\log|\mathcal{X}|}
  \right).
\]
Combining with \eqref{eq:conditional-final} yields the claim with
$c_1 = c_{\mathrm{J}}/2$ and $C := 4C_{\mathrm{M}}/c_{\mathrm{J}}$.
\end{proof}

The previous lemma establishes a lower bound of order $|\mathcal X||\mathcal Y|/n$ holding with high probability provided the confidence level $\delta$ lies in a high-probability regime. We now complement this result by deriving a lower bound that explicitly depends on $\delta$ and which holds for arbitrary confidence levels.

\begin{lemma}[Confidence-dependent lower bound]
\label{lem:confidence-lower-bound}
There exist universal constants $C_1, C_2, c_1, c_2 > 0$ for which the following
holds. Let $\mathcal{X}, \mathcal{Y}$ be finite sets with $|\mathcal{X}| \geq C_1$,
$|\mathcal{Y}| \geq C_2$. Suppose $n \geq |\mathcal{X}||\mathcal{Y}|$ and set
\[
    m^\ast := 1 + \frac{e}{4}|\mathcal{X}|^{1/4}\log|\mathcal{X}|,
  \qquad
  \delta_{\min} := \max\Bigl\{\bigl(1-\frac{1}{2|\mathcal{X}|}\bigr)^{n}, 
  \bigl(4m^\ast/|\mathcal{X}|\bigr)^{8/7}\Bigr\}.
\]
Then, for any estimator $\widehat{P}_{Y|X}$ based on $n$ \iid samples and any
$\delta \in [\delta_{\min}, e^{-1})$, there exists a joint distribution $P$ on
$\mathcal{X} \times \mathcal{Y}$ such that
\begin{equation}
\label{eq:final-bound}
  \P_P\left(
    R\bigl(\widehat{P}_{Y|X}\bigr)
    \geq c_1\frac{\log(|\mathcal{X}||\mathcal{Y}|)\log(1/\delta)}{n}
  \right)
  \geq c_2\delta.
\end{equation}
\end{lemma}

\begin{proof}
We first establish a lower bound that captures the dependence on $\log|\mathcal X|$.
For $u,v\in(0,1)$, set $\mathrm{kl}(u,v):=\mathrm{KL}(\bernoullidist(u),\bernoullidist(v))$.
From $(1-p)\log\frac{1-p}{1-q}\ge(1-p)\bigl(1-\frac{1-q}{1-p}\bigr)=q-p\ge-p$, one has
\begin{equation}\label{eq:kl-lb}
  \mathrm{kl}(p,q)\ge p\log\frac pq-p,\qquad p,q\in(0,1).
\end{equation}
Let $a:=1-\delta^{1/n}$ and $p_1:=a|\mathcal X|$. The
assumption $\delta\ge(1-\frac{1}{2|\mathcal X|})^n$ yields $a\le\frac{1}{2|\mathcal X|}$
hence $p_1\le\frac{1}{2}$. Moreover, since $a\le\frac12$, from $a\le-\log(1-a)\le 2a$ we have that
\[
  \frac{\log(1/\delta)}{2n}\;\le\;a\;\le\;\frac{\log(1/\delta)}{n}.
\] We identify $\mathcal X$ with $\{1,\dots,|\mathcal X|\}$ and
assume $\{0,1\}\subseteq\mathcal Y$. For each $j\in\mathcal X$, let $P^{(j)}$ be the joint law under which
$X\sim\mathrm{Unif}(\mathcal X)$, $P^{(j)}(Y=1\mid X=j)=p_1$ and
$P^{(j)}(Y=0\mid X=x)=1$ for every $x\neq j$. Let
$E:=\{Y_1=\dots=Y_n=0\}$. Only class $j$ carries mass on $Y=1$ so for every $j$,
\begin{equation}\label{eq:E}
  \P_{P^{(j)}}(E)=(1-p_1/|\mathcal X|)^n=(1-a)^n=\delta.
\end{equation}
On $E$ the sample equals $((X_i,0))_{i\le n}$ so $\widehat q_x:=\widehat P_{Y|X}(1\mid x)$
and $\widehat P_{Y|X}(0\mid x)$ are fixed functions of $(X_1,\dots,X_n)$,
identical under every $P^{(j)}$. Under $P^{(j)}$, the conditional law is
$\bernoullidist(p_1)$ at $x=j$ and the Dirac mass $\delta_0$ at
$x\ne j$. Since $\widehat P_{Y|X}(0\mid x)\le 1-\widehat q_x$ for every $x$, at $x=j$,
\[
  \mathrm{KL}\bigl(P^{(j)}_{Y\mid j},\widehat P_{Y\mid j}\bigr)
  = p_1\log\frac{p_1}{\widehat q_j}
    +(1-p_1)\log\frac{1-p_1}{\widehat P_{Y|X}(0\mid j)}
  \ge p_1\log\frac{p_1}{\widehat q_j}
    +(1-p_1)\log\frac{1-p_1}{1-\widehat q_j}
  = \mathrm{kl}(p_1,\widehat q_j).
\]
While for $x\ne j$, $\mathrm{KL}(\delta_0,\widehat P_{Y\mid x})
=-\log\widehat P_{Y|X}(0\mid x)\ge-\log(1-\widehat q_x)$. Averaging over
$x\sim\mathrm{Unif}(\mathcal X)$, the risk under $P^{(j)}$ satisfies
\[
  R_j:=R_{P^{(j)}}(\widehat P_{Y|X})\ \ge\ \underline R_j
  :=\frac1{|\mathcal X|}\Big[\mathrm{kl}(p_1,\widehat q_j)
      +\sum_{x\ne j}\bigl(-\log(1-\widehat q_x)\bigr)\Big].
\]
Let $\tau:=\frac{1}{4} a\log|\mathcal X|$ and set $\mathcal G:=\{j\in\mathcal X:\underline R_j<\tau\}$. For $j\in\mathcal G$, the first term gives \[\mathrm{kl}(p_1,\widehat q_j)<|\mathcal X|\tau
=\frac{1}{4}p_1\log|\mathcal X|,\] 
so \eqref{eq:kl-lb} forces
$\widehat q_j>p_1 e^{-1}|\mathcal X|^{-1/4}=:\beta$ and the second gives
\[
\sum_{x\ne j}\widehat q_x\le\sum_{x\ne j}(-\log(1-\widehat q_x))<\tfrac14 p_1\log|\mathcal X|.
\]
Hence, for any $j\in\mathcal G$, the remaining indices $x\in\mathcal G\setminus\{j\}$ satisfy
$\widehat q_x>\beta$ and appear in the preceding sum so
$(|\mathcal G|-1)\beta<\frac{1}{4} p_1\log|\mathcal X|$ that is,
\begin{equation}\label{eq:few-good}
  |\mathcal G|\le m^\ast:=1+\frac {e}{4}|\mathcal X|^{1/4}\log|\mathcal X|
  \qquad\text{on }E.
\end{equation}
Let $Q$ be the law of $(X_1,\dots,X_n)$ \iid uniform on $\mathcal X$ with
$Y\equiv0$. Then $Q$ is supported on $E$ and for $N(j)=\#\{i:X_i=j\}$ one has
$\mathrm dP^{(j)}/\mathrm dQ=(1-p_1)^{N(j)}=:w_j$ on $E$ and
$\E_Q[w_j]=(1-a)^n=\delta$. Let $G_j:=\mathbf 1\{j\in\mathcal G\}$. Then
\[
  \frac1{|\mathcal X|}\sum_j\P_{P^{(j)}}(E,\ \underline R_j\ge\tau)
  =\delta-\E_Q\Big[\frac1{|\mathcal X|}\sum_j w_j G_j\Big].
\]
By \eqref{eq:few-good}, $\sum_j w_j G_j\le\sum_{k=1}^{m^\ast}w_{(k)}$ and for every integer $t\ge0$,
\[
  \sum_{k=1}^{m^\ast}w_{(k)}\le A+B,\qquad
  A:=\sum_j w_j\mathbf 1\{N(j)\le t\},\quad B:=m^\ast(1-p_1)^{t+1}.
\]
Under $Q$, each $N(j)$ is $\mathrm{Bin}(n,1/|\mathcal X|)$, and Lemma~\ref{lem:tilting} (Appendix~\ref{app:tilting}) gives
\[
  \E_Q[A]=|\mathcal X|\delta\widetilde{\mathbb P}(\widetilde N\le t),
  \qquad \widetilde N\sim\mathrm{Bin}(n,\widetilde p),\quad
  \widetilde p=\frac{1-p_1}{|\mathcal X|(1-a)}.
\]
The mean of $\widetilde N$ is
$\widetilde\mu:=n\widetilde p=\mu\frac{1-p_1}{1-a}\ge\mu(1-p_1)$ with $\mu:=n/|\mathcal X|$. We fix
\[
  t:=\Big\lfloor\widetilde\mu-\sqrt{2\widetilde\mu\ln4}\Big\rfloor,
\]
and bound $A$ and $B$ separately.
For $A$, since $t\le\widetilde\mu-\sqrt{2\widetilde\mu\ln4}$, Chernoff inequality
$\widetilde{\mathbb P}(\widetilde N\le\widetilde\mu-s)\le\exp(-s^2/(2\widetilde\mu))$
for $s\in[0,\widetilde\mu]$ \cite[Ch.~2]{boucheron2013concentration}, applied
with $s=\sqrt{2\widetilde\mu\ln4}$ (admissible since
$\widetilde\mu\ge\mu/2\ge|\mathcal Y|/2\ge 8\ln4$ ensures $s\le\widetilde\mu$), gives
\[
  \widetilde{\mathbb P}(\widetilde N\le t)\le e^{-\ln4}=\frac{1}{4},
  \qquad\text{so}\qquad
  \frac{\E_Q[A]}{|\mathcal X|}\le\frac{\delta}{4}.
\]
For $B$, set $r:=-\log(1-p_1)\in[p_1,1]$. Then, using $p_1\le\frac12$ and $a\ge\log(1/\delta)/(2n)$,
\[
  r\widetilde\mu\ge p_1\mu(1-p_1)=an(1-p_1)\ge\frac{1}{4}\log(1/\delta),
\]
and since $t\ge\widetilde\mu/2-1$,
\[
r(t+1)\ge\frac18\log(1/\delta)\ge\log\frac{4m^\ast}{\delta|\mathcal X|}
  \qquad\text{whenever}\qquad
  \delta\ge\big(4m^\ast/|\mathcal X|\big)^{8/7},
\]
hence $B/|\mathcal X|\le\delta/4$.
The two bounds give $\E_Q\big[\frac1{|\mathcal X|}\sum_j w_j G_j\big]\le\delta/2$ so that
\[
  \frac1{|\mathcal X|}\sum_j\P_{P^{(j)}}(\underline R_j\ge\tau)
  \ge\delta-\frac\delta2=\frac\delta2,
\]
and there exists $j$ with $\P_{P^{(j)}}(R_j\ge\tau)\ge\delta/2$. Finally
$a\ge\log(1/\delta)/(2n)$ gives $\tau\ge\frac{\log|\mathcal X|\log(1/\delta)}{8n}$ so with
$P=P^{(j)}$,
\begin{equation}\label{eq:boundX}
  \P_P\Big(R(\widehat P_{Y|X})\ge\frac{\log|\mathcal X|\log(1/\delta)}{8n}\Big)\ge\frac\delta2.
\end{equation}

We now complement this with a second argument that captures the dependence on
$\log|\mathcal Y|$. By Lemma~1 of \cite{mourtada2026estimation}, for any estimator
$\widehat P_Y$ and any $\delta'\in(e^{-n},e^{-1})$ there exists a distribution $P_Y$ on
$\mathcal Y$ such that
\begin{equation}\label{eq:Mourtada}
  \P_{P_Y}\Big(\mathrm{KL}(P_Y,\widehat P_Y)\ge\frac{\log|\mathcal Y|\log(1/\delta')}{14n}\Big)\ge\delta'.
\end{equation}
The bound $\delta<e^{-1}$ holds by assumption and $\delta\ge\delta_{\min}\ge e^{-n}$ since
$1-\tfrac1{2|\mathcal X|}\ge e^{-1}$. Hence \eqref{eq:Mourtada} applies with $\delta'=\delta$.
Fix $x_0\in\mathcal X$ and let $P$ be the joint law on $\mathcal X\times\mathcal Y$ under
which $X=x_0$ almost surely and $Y\sim P_Y$ independently. Then,
\[
  R(\widehat P_{Y|X})=\E_{X\sim P_X}\bigl[\mathrm{KL}(P_{Y|X},\widehat P_{Y|X})\bigr]
  =\mathrm{KL}(P_Y,\widehat P_{Y|X=x_0}),
\]
so \eqref{eq:Mourtada} gives
\begin{equation}\label{eq:boundY}
  \P_P\Big(R(\widehat P_{Y|X})\ge\frac{\log|\mathcal Y|\,\log(1/\delta)}{14n}\Big)\ge\delta.
\end{equation}
The bounds \eqref{eq:boundX} and \eqref{eq:boundY} hold for possibly different
distributions $P$. From $\max\{\log|\mathcal X|,\log|\mathcal Y|\}\ge\tfrac12\log(|\mathcal X||\mathcal Y|)$,
at least one of the two constructions satisfies
\[
  \P_P\Big(R(\widehat P_{Y|X})\ge\frac{\log(|\mathcal X||\mathcal Y|)\log(1/\delta)}{28n}\Big)
  \ge\frac\delta2.
\]
With $c_1:=1/28$ and $c_2:=1/2$, the conclusion \eqref{eq:final-bound} follows.
\end{proof}

The two previous lemmas provide complementary lower bounds. We now show how to combine them to obtain the stated minimax lower bound in probability of Theorem \ref{thm:lower-bound-conditional}.

\begin{proof}[Proof of Theorem~\ref{thm:lower-bound-conditional}]
Let $\widehat{P}_{Y|X}$ be any estimator based on $n$ \iid samples and let
$\delta\in[\delta_{\min},\frac12)$. In particular,
$\delta\ge\delta_{\min}\ge\exp(-2n/|\mathcal{X}|)$. We consider two cases depending on which term in the rate dominates.

\medskip
\noindent\textbf{Case 1:}
$\dfrac{|\mathcal{X}||\mathcal{Y}|}{n}
  \geq \dfrac{\log(|\mathcal{X}||\mathcal{Y}|)\log(1/\delta)}{n}$.

\medskip\noindent
By Lemma~\ref{lem:dimension-lower-bound}, provided $|\mathcal{Y}| \geq C$ and $n \geq |\mathcal{X}||\mathcal{Y}|$ that holds by hypothesis, there exist universal constants $c_{\mathrm{dim}}, c_2' > 0$ and a distribution $P$ such that
\[
  \P_P\left(
    R(\widehat{P}_{Y|X})
    \geq c_{\mathrm{dim}} \frac{|\mathcal{X}||\mathcal{Y}|}{n}
  \right) \geq
  1 - 7\exp\left(-c_2'\frac{|\mathcal{X}||\mathcal{Y}|}{\log|\mathcal{X}|}
  \right).
\]
Since $|\mathcal{Y}| \geq C_0$ with $C_0$ chosen large enough so that
$7\exp(-c_2'|\mathcal{X}||\mathcal{Y}|/\log|\mathcal{X}|) \leq 1/2$ for all
$|\mathcal{X}| \geq 2$, the right-hand side is at least $1/2 \geq \delta$.
Since we are in Case~1,
$|\mathcal{X}||\mathcal{Y}|/n \geq \frac{1}{2}\bigl(
  |\mathcal{X}||\mathcal{Y}|/n
  + \log(|\mathcal{X}||\mathcal{Y}|)\log(1/\delta)/n
\bigr)$, so
\[
  \P_P\left(
    R(\widehat{P}_{Y|X})
    \geq \frac{c_{\mathrm{dim}}}{2}
    \frac{|\mathcal{X}||\mathcal{Y}|
      + \log(|\mathcal{X}||\mathcal{Y}|)\log(1/\delta)}{n}
  \right)
  \geq \delta.
\]

\medskip
\noindent\textbf{Case 2:}
$\dfrac{|\mathcal{X}||\mathcal{Y}|}{n}
  < \dfrac{\log(|\mathcal{X}||\mathcal{Y}|)\log(1/\delta)}{n}$.

\medskip\noindent
We verify the hypotheses of Lemma~\ref{lem:confidence-lower-bound}.
The assumption $n \geq |\mathcal{X}||\mathcal{Y}|$ and $\delta \geq \exp(-2n/|\mathcal{X}|)$ hold by hypothesis. It remains to check $\delta < e^{-1}$. The case condition gives
\[
  \log(1/\delta)
  > \frac{|\mathcal{X}||\mathcal{Y}|}{\log(|\mathcal{X}||\mathcal{Y}|)}.
\]
Since $|\mathcal{X}| \geq 2$ and $|\mathcal{Y}| \geq 2$, we have
$|\mathcal{X}||\mathcal{Y}| \geq 4 > e$ so
$|\mathcal{X}||\mathcal{Y}|/\log(|\mathcal{X}||\mathcal{Y}|) \geq 1$,
which gives $\log(1/\delta) > 1$, \ie $\delta < e^{-1}$. Hence Lemma~\ref{lem:confidence-lower-bound} applies and there exist universal
constants $c_{\mathrm{conf}}, c_4 > 0$ and a distribution $P$ such that
\[
  \P_P\left(
    R(\widehat{P}_{Y|X})
    \geq c_{\mathrm{conf}}
\frac{\log(|\mathcal{X}||\mathcal{Y}|)\log(1/\delta)}{n}\right)\geq c_4\delta.
\]
Since we are in Case~2,
$\log(|\mathcal{X}||\mathcal{Y}|)\log(1/\delta)/n \geq
\frac{1}{2}\bigl(
  |\mathcal{X}||\mathcal{Y}|/n
  + \log(|\mathcal{X}||\mathcal{Y}|)\log(1/\delta)/n
\bigr)$, so
\[
  \P_P\left(
    R(\widehat{P}_{Y|X})
    \geq \frac{c_{\mathrm{conf}}}{2}
    \frac{|\mathcal{X}||\mathcal{Y}|
      + \log(|\mathcal{X}||\mathcal{Y}|)\log(1/\delta)}{n}
  \right)\geq c_4\delta.
\]
Setting $c_1 := \frac{1}{2}\min(c_{\mathrm{dim}}, c_{\mathrm{conf}})$
and $c_2 := \min(1, c_4)$, in both cases there exists a joint distribution $P$ on $\mathcal{X} \times \mathcal{Y}$ such that
\[
  \P_P\left(
    R(\widehat{P}_{Y|X})
    \geq c_1
    \frac{|\mathcal{X}||\mathcal{Y}|
      + \log(|\mathcal{X}||\mathcal{Y}|)\log(1/\delta)}{n}
  \right)\geq c_2\delta,
\]
which completes the proof.
\end{proof}

\section{Discussion}

We have established a complete minimax characterization in probability for conditional distribution estimation under the Kullback--Leibler loss on finite alphabets. The minimax rate is given, up to universal constants, by
\[
  \frac{|\mathcal{X}||\mathcal{Y}| + \log(|\mathcal{X}||\mathcal{Y}|)\log(1/\delta)}{n},
\]
and is achieved by a confidence-dependent smoothing of the empirical joint distribution. The upper bounds follow from a systematic reduction of the conditional KL risk to a joint KL
divergence (Lemma~\ref{thm:conditional-to-joint}). This reduction is not merely a proof device. It rather yields a general principle for transferring minimax-optimal guarantees from joint to conditional estimation which also includes distribution-dependent bounds governed by the effective support size in sparse
regimes. Beyond the purely discrete setting, it also yields a complete characterization of the minimax cost of histogram prediction when the covariate is continuous as formalized in
Section~\ref{sec:histograms}. In fact, no histogram estimator with $k$ cells can achieve an estimation error below the order $(k|\mathcal{Y}| + \log(k|\mathcal{Y}|)\log(1/\delta))/n$, for any fixed partition.

The main novelty of this work, however, lies in the lower bounds. Prior to this work, it was conceivable that the confidence-dependent term in the minimax rate would scale as $\log(|\mathcal{Y}|)/n$ rather than $\log(|\mathcal{X}||\mathcal{Y}|)/n$ since the loss is defined through conditional distributions on $\mathcal{Y}$ and the naive class-wise intuition suggests that the difficulty should be driven by the conditional alphabet alone. Theorem~\ref{thm:lower-bound-conditional} rules out this possibility and shows that the full joint alphabet size is unavoidable in the
confidence-dependent term. This is a non-trivial statement. Indeed, unlike dimension terms, which follow from parameter counting, deviation terms are governed by the difficulty of controlling rare events and there is no a priori reason why the marginal
structure of $\mathcal{X}$ should influence the concentration behavior of the conditional risk. The proof requires constructions that are fundamentally different from those used in the
joint estimation setting of \cite{mourtada2026estimation} where two-point distributions suffice. In the conditional setting, the risk involves an average over $\mathcal{X}$ so
distributions concentrated on a single pair $(x, y)$ do not produce a non-trivial conditional loss and more structured families of joint distributions are needed.

Several directions remain open. Extending the minimax characterization to countably infinite alphabets under appropriate tail assumptions on $P_{X,Y}$ would require new techniques to handle the interplay between the marginal of $X$ and the effective support of the conditional laws. In the sequential prediction setting, where the learner observes $(X_t, Y_t)$ one at a
time and predicts under log-loss, the connection to context-tree methods
\cite{willems1995context-basic, buhlmann1999variable} suggests that similar rates should be achievable though the high-probability analysis may differ substantially from the batch case
studied here. Finally, whether a single estimator can achieve the minimax rate simultaneously for all confidence levels $\delta$ without prior knowledge of $\delta$ remains an open question.

\section*{Acknowledgments}
The author is grateful to Alexandre Tsybakov and Jaouad Mourtada for their
guidance and for many valuable discussions throughout this work.

{  \bibliography{biblio}
  \bibliographystyle{alpha}
} 
\newpage
\appendix
\section{Appendix}
\label{app:tilting}

\begin{lemma}[]
\label{lem:tilting}
Let $N\sim\mathrm{Bin}(n,1/|\mathcal X|)$, let $p_1\in(0,1)$ and set
$a:=p_1/|\mathcal X|$. Then for every integer $t\ge 0$,
\[
  \E\bigl[(1-p_1)^{N}\indic{N\le t}\bigr]
  = (1-a)^n\widetilde{\mathbb P}(\widetilde N\le t),
  \qquad
  \widetilde N\sim\mathrm{Bin}(n,\widetilde p),\quad
  \widetilde p=\frac{1-p_1}{|\mathcal X|(1-a)}.
\]
\end{lemma}

\begin{proof}
For $0\le k\le t$,
\[
  (1-p_1)^k\binom nk\Bigl(\frac1{|\mathcal X|}\Bigr)^k
    \Bigl(1-\frac1{|\mathcal X|}\Bigr)^{n-k}
  = \binom nk\Bigl(\frac{1-p_1}{|\mathcal X|}\Bigr)^k
    \Bigl(1-\frac1{|\mathcal X|}\Bigr)^{n-k}.
\]
Writing $\frac{1-p_1}{|\mathcal X|}+1-\frac1{|\mathcal X|}=1-a$ and
$\widetilde p=\frac{(1-p_1)/|\mathcal X|}{(1-p_1)/|\mathcal X|+1-1/|\mathcal X|}
=\frac{1-p_1}{|\mathcal X|(1-a)}$, the right-hand side equals
$(1-a)^n\binom nk\widetilde p^{k}(1-\widetilde p)^{n-k}$. Summing over
$0\le k\le t$ yields the claim.
\end{proof}

\end{document}